\documentclass[11pt]{article}

\usepackage[T1]{fontenc}
\usepackage{newtxtext,newtxmath}
\usepackage[margin=1in]{geometry}
\usepackage{setspace}
\usepackage{amsmath,bm}
\usepackage{graphicx}
\usepackage{booktabs}
\usepackage{caption,subcaption}
\usepackage{placeins}
\usepackage[hidelinks]{hyperref}
\usepackage{tabularx}
\usepackage{url}
\usepackage{algorithm}
\usepackage{algpseudocode}
\usepackage{tikz}
\usepackage{xcolor}
\usepackage[numbers,sort&compress]{natbib}

\newcommand{\blue}{\color{black}}

\title{Generating a Diverse Set of Near-Optimal Solutions: Why and How}
\author{%
Dick den Hertog\\
\small Amsterdam Business School, University of Amsterdam, Amsterdam, The Netherlands\\
\small \href{mailto:d.denhertog@uva.nl}{d.denhertog@uva.nl}
\and
Jean Pauphilet\\
\small London Business School, Management Science \& Operations, London, United Kingdom\\
\small \href{mailto:jpauphilet@london.edu}{jpauphilet@london.edu}
\and
Baizhi Song\\
\small  Wisconsin School of Business, University of Wisconsin--Madison, Madison (WI), United States\\
\small \href{mailto:baizhi.song@wisc.edu}{baizhi.song@wisc.edu}
\and
Justin Starreveld\\
\small Amsterdam Business School, University of Amsterdam, Amsterdam, The Netherlands\\
\small \href{mailto:justinstarreveld@gmail.com}{justinstarreveld@gmail.com}
}
\date{}

\begin{document}
\maketitle

\begin{abstract}
{\bf Problem definition:} 
Optimization models can support many operations management (OM) decisions. The ability to translate these mathematical solutions into practical impact, however, often depends on implementation considerations, stakeholder preferences, or uncertainty that the model does not capture. In these contexts, computing a diverse set of near-optimal solutions can be of critical importance. Such a diverse set enables decision-makers to select among high-quality alternatives while considering additional, possibly unmodeled, criteria. Despite its practical relevance, this is frequently overlooked in applied settings, academic literature, and standard textbooks. 
{\bf Methodology/results:}
We {\blue encourage practice-based researchers to generate} 
diverse near-optimal solutions {\blue of OM optimization models more frequently}, by illustrating their practical relevance through two real-world use cases. 
{\bf Managerial implications:}
This OM Forum paper
underscores the relevance of generating diverse near-optimal solutions for practice. In particular, we illustrate the practicality of a simple random-direction heuristic, which can be readily adopted by practitioners and integrated into existing software. We also delineate new research directions for our community related to generating and recommending multiple near-optimal solutions, which could have substantial practical impact.
\end{abstract}
\noindent\textbf{Keywords:} Optimization, Generating alternatives, Near-optimality, Diversity, Implementation

\section{Introduction} \label{sec:intro}
Since the late 1940s, mathematical modeling and optimization have provided the tools to operate and improve the efficiency of a wide variety of economic, industrial, financial,
and military systems. 
Motivated by the potential to ``contribute to the well-being and stability of the world'' \citep[][Foreword]{dantzig1997linear}, Operations Research has devoted much of its effort to developing sophisticated models (to capture even more intricacies of real-world systems) together with algorithms that compute optimal solutions of these optimization problems on increasingly larger scales. {\blue The} Operations Management (OM) {\blue domain} 
has {\blue greatly} 
benefited from {\blue and contributed to the advances in} 
optimization models and techniques.
However, irrespective of how complex they are, models are {\blue often} approximations of reality {\blue and} there remain aspects of the system that cannot be accurately taken into account mathematically. Even multi-objective models, although they provide a more nuanced description of the desirable properties of a solution, cannot claim to be perfectly exhaustive {or} accurate. For this reason, over-confidence or over-reliance on an \emph{optimal} solution can be counterproductive in practice. Indeed, the actual quality of a decision might be imperfectly estimated by the model, and there might be qualitative aspects about a solution that are relevant to the decision-maker but not explicitly included in the model.

Consequently, {\blue in settings where relevant implementation considerations are difficult to account for directly,} a reasonable use of optimization models---a view largely corroborated by practitioners---is to generate a set of \emph{good} solutions, and to let the decision-maker pick which solution to implement.
Google Maps, for example, not only generates the shortest route, but also several alternative routes that may have somewhat longer distances and differ significantly from one another. The user can then decide which one is the best route for them, also based on criteria other than length or duration. 
The practical need for ``generating alternatives'' {was} recognized early in the history of our field, see, e.g., the Modeling to Generate Alternatives (MGA) approach of \citet{brill1982modeling,brill1990mga} or the discussion on the impact of multiple optimal solutions on policy recommendations by \citet{paris1981multiple,paris1983multiple}. 

Some application areas, such as energy management, commonly report and analyze a set of solutions, using variants of MGA or simple sampling heuristics \citep[e.g.,][]{decarolis2011using,pedersen2021modeling,lombardi2025near}. 
However, in most practice-based OM papers, the analysis focuses on a single optimal solution, ignoring the fact that other (near-)optimal solutions might be qualitatively very different.
For example, we checked all finalists from the 2020--2025 editions of the Franz Edelman Award. Of the 31 papers that use numerical optimization approaches, 26 ultimately focus on a single optimized solution or recommendation rather than deliberately presenting a set of alternatives for decision-maker consideration. \citet{heiney2021intel,liang2022lenovo,peters2022world,wu2023general} generate Pareto-efficient frontiers, while \citet{borndorfer2021deutsche} consider multiple candidate solutions obtained under different scenarios or model specifications. Notably, however, none of these papers deliberately generates a set of structurally diverse near-optimal solutions for the same model, objective, and input data. 
We can make a similar observation about the finalists of {the 2017--2025} editions of the M\&SOM Practice-based Research competition: four of the 18 works using optimization methods report multiple solutions, generated by trading-off two objectives \citep{li2019product,bertsimas2025decarbonizing,ye2026contextual,peng2026flexible}. 

We also reviewed several textbooks on Operations Research, Analytics, and Optimization \citep{taha2013operations,hillier2005introduction,rardin1998optimization}. All of them cover sensitivity analysis and multi-objective optimization (e.g., goal programming), but none of them explain why or how to generate a diverse set of near-optimal solutions. Optimization is systematically presented as a tool to produce a single optimal solution. 
Only \citet{hillier2005introduction} recognize the relevance of generating alternatives---``a number of alternative solutions (perhaps solutions that are optimal for one of several plausible versions of the model and its input data) may be presented to management for the final selection'' (chapter 2.3, p.~17)---but how to generate these alternatives is not formally addressed beyond sensitivity analysis.

As a result, sensitivity (what-if) analyses and multi-objective optimization are widely used. They help practitioners understand the behavior of their model and the resulting optimal solution with respect to its input parameters. 
Generating a diverse set of near-optimal solutions serves a different purpose.
By setting diversity as an objective, it deliberately produces structurally different solutions that are nevertheless high-performing for the same (multi-objective) model and same input parameters, so that decision-makers gain more insights about the decision problem they are facing and can choose a policy that looks attractive due to unmodeled factors (such as practical feasibility, politics, aesthetics, stakeholder preferences, etc.), as originally advocated by \citet{brill1979optimization}. Generating a diverse set of near-optimal solutions could thus serve as a complement to tools like sensitivity analysis or multi-objective optimization.

In this OM Forum paper, 
our objectives are twofold: on the practical side, we 
advocate for 
{\blue generating diverse near-optimal solutions in OM applications where relevant implementation considerations are difficult to model, stakeholder preferences are not fully specified, or flexibility among high-quality solutions is valuable;}
on the research side, we encourage OM scholars to explore the rich set of questions related to generating alternatives, sharing them with practitioners, and maximizing impact. The rest of the paper is organized as follows: (i) We present the motivations and algorithms proposed in the literature for generating alternatives, and contextualize these motivations in the recent OM literature (Section~\ref{sec:relatedwork}).
For the interested reader, we also provide a more technical review and computational assessment in Appendix \ref{sec:litreview}.
(ii) We illustrate the value of generating diverse near-optimal solutions in practice, even for problems with only continuous variables, by applying a simple heuristic to two real-world use cases (Section~\ref{sec:use_cases}).
(iii) We highlight potential research directions, both practical and methodological, for the OM community (Section~\ref{sec:conclusion}).

\section{Related Work} \label{sec:relatedwork}
In this section, we briefly review the existing literature on generating alternatives, with a focus on why and how. 
As is clear from this review, the original motivation for generating diverse near-optimal solutions forty years ago is still relevant today, and approaches exist to solve this problem effectively. 

\subsection{Motivation for generating alternatives}
The first motivation for generating alternatives is the existence of hard-to-quantify, unmodeled considerations for the decision-maker, such as political or equity concerns \citep{brill1979optimization,brill1982modeling,brill1990mga,glover2000scatter}---a motivation largely echoed by subsequent works \citep[e.g.,][]{danna2007generating,danna2009select,petit2019enriching,church2020generating,ahanor2023diversitree}.
Indeed, there can be a variety of solutions that are comparable with respect to the modeled objectives. In this case, a diverse set of near-optimal solutions gives decision-makers options that may outperform the nominal optimum on the unmodeled criteria or on post-hoc preferences. 
A related issue, but less severe than model misspecification, is data uncertainty. 
A diverse set of near-optimal solutions provides alternative options and a hedge against uncertainty in input parameters such as costs, demands, or forecasts \citep{paris1981multiple,danna2009select,church2020generating,ahanor2023diversitree}.

\citet{paris1981multiple} also argues that the existence of multiple optimal solutions is informative in itself and can help decision-makers better understand the structure and the trade-offs of the problem they are faced with; see the vivid comment \citep{mccarl1983multiple} and response \citep{paris1983multiple} following their publication. Similarly, diverse near-optimal alternatives can generally help decision-makers gain insights and understanding \citep{brill1982modeling}. 

There are also behavioral reasons why presenting a diverse set of possible solutions to decision-makers may be beneficial. Presenting a single solution can anchor decision-makers cognitively, leading to biases known as cognitive hysteresis/myopia or positive test strategies \citep{brill1990mga}. Presenting a set of diverse alternatives instead stimulates human judgment and creativity \citep{brill1979optimization}, better supports deliberation between multiple stakeholders \citep{chang1982use}, and can lead to better outcomes \citep{brill1990mga}, thus corroborating empirical evidence on the value of initial disagreement for group judgment \citep{sniezek1989accuracy}. 

Finally, several studies present a diverse set of near-optimal solutions as an input to another algorithm such as a branch-and-cut algorithm \citep{danna2007generating}, metaheuristics \citep{glover2000scatter}, or simulations and sensitivity analyses \citep{byers1984determining,ahanor2023diversitree}.

It is noteworthy that these different motivations apply equally to problems with continuous or discrete decision variables, which contrasts with the state of the methodological literature, as acknowledged, for example, in \citet{ahanor2023diversitree} and as we review in {\blue a} following section.

\subsection{Motivation for OM}
The motivations reviewed above are largely agnostic to the type of decision-making process considered and broadly apply to any field using optimization to support decisions. We now highlight three salient considerations in operations management, which make the case for diverse near-optimal solutions even more compelling for the OM community.

\paragraph{Operational resilience}
Designing operations that are resilient to disruptions \citep{tang2006robust,snyder2016orms} is a core theme of recent OM research. The dominant paradigm relies on incorporating flexible recourse options, for example by investing in flexible capacity \citep{vanmieghem1998investment} or dual sourcing. Generating a diverse set of near-optimal solutions can support the discovery and construction of these flexible options by highlighting structural differences between high-quality solutions. In a supply management context, for example, a diverse set of solutions may contain strategies that rely on different suppliers, routes, or resources {\blue \citep[see, e.g.,][]{trapp2016identifying}}. These strategies could be used as different contingency plans in case of a disruption or be used to define a hybrid multi-sourcing strategy that is more resilient. Unlike scenario-based robust or stochastic optimization, diversity provides a framework to elicit a broad set of options without having to anticipate specific disruption scenarios ex ante.

\paragraph{Decentralized and human-in-the-loop implementation} In many OM settings, the team that formulates and solves the optimization model is not the one that implements its recommendation. Production plans, staffing schedules, or investment decisions computed centrally are executed by plant managers, franchisees, or field agents who hold local, hard-to-formalize information and incentives. 
{\blue A prerequisite for model development is therefore for analytics teams to work with local decision-makers to help them articulate some of the objectives they want to achieve, a notably difficult task in itself \citep{bond2008generating}.}
Evidence from the psychology and organizational behavior literature {\blue also} suggests that providing a single recommendation, even more so when the recommendation is known to be algorithmically generated, can create resistance to adoption \citep[see, e.g.,][]{dietvorst2015algorithm,longoni2019resistance}, while offering to choose among several alternatives increases stakeholders' buy-in and adoption \citep{patall2008effects,fink2024let,dietvorst2018overcoming}. 
{\blue Human decision-makers are not well equipped to generate such alternatives without assistance \citep{siebert2015creating}.}
In these settings, {\blue providing} a diverse menu of near-optimal solutions could enable the central planner to delegate implementation while giving local experts the discretion to choose an alternative that best fits their needs.

\paragraph{Incorporating ambiguous objectives such as fairness} When it comes to scarce resource allocation, there is a well-known trade-off between efficiency and fairness \citep{bertsimas2012efficiency}, namely maximizing total utility (e.g., minimizing cost or maximizing profit) vs. equally distributing utility across units. 
Fairness, however, is an ambiguous notion. Several definitions have been proposed and used in the literature \citep{mitchell2021algorithmic,xinying2023guide}. It is not always clear {\blue upfront} which notion of fairness should be given precedence. Practitioners themselves might not be able to express their conception of fairness ex ante. However, following \citet{amartya2009idea}, they might have `a strong perception of manifest injustice'. In other words, by being offered a menu of near-optimal but structurally diverse solutions, they might be able to select a solution that best matches their implicit fairness notion or even to elicit a fairness metric that is most aligned with their perception. 

\subsection{Methods for generating alternatives}
Meaningful alternatives should satisfy two properties \citep{brill1982modeling}: First, they should achieve good performance with respect to the focal optimization problem. Second, they should be structurally different from one another, which we refer to as being `diverse'. We provide a high-level review of existing methods in this section and refer the interested reader to Appendix \ref{sec:litreview} for a more formal treatment.

\paragraph{Continuous decisions} The ``Modeling to Generate Alternatives''~(MGA) algorithm was first proposed by~\citet{brill1982modeling} for linear optimization problems with continuous variables. In short, it generates $k$ alternatives by solving $k$ linear optimization problems with different cost vectors. \citet{brill1982modeling} propose a deterministic method to generate a different cost vector at each iteration, while \citet{chang1982efficient,chang1982use} use random sampling.

\paragraph{Discrete decisions} 
The generation (or enumeration) of diverse near-optimal solutions has received sustained interest from the mixed-integer optimization (MIO) community \citep[see, e.g.,][]{glover1998heuristic,glover2000scatter,danna2007generating,danna2009select,ahanor2023diversitree}. Because of the combinatorial nature of the problem, even describing the set of near-optimal solutions is a challenging task. Consequently, methods need to simultaneously populate a pool of near-optimal solutions and curate this pool (to limit the number of alternatives).
This is typically done within a branch-and-bound procedure by keeping high-quality solutions and near-optimal nodes in memory while solving the MIO problem, as in the \texttt{OneTree} algorithm of~\citet{danna2007generating}. Exact and heuristic selection methods \citep{glover1998heuristic,danna2009select} can be implemented to curate the solution pool to maximize diversity. 
The \texttt{DiversiTree} algorithm of \citet{ahanor2023diversitree} goes one step further and incorporates diversity-aware branching heuristics. 

Despite the fact that generating diverse near-optimal solutions is equally relevant for problems with continuous variables as it is for problems with discrete variables, it has received imbalanced attention from a methodological point of view, which has translated into an imbalance in available implementations as well, as we discuss in the next section. 

\subsection{Toolkit for practice-based researchers}
For discrete or combinatorial optimization problems, many commercial and non-commercial solvers (see Table \ref{tab:solver.pool} in Appendix \ref{sec:litreview}) implement the \texttt{OneTree} algorithm of~\citet{danna2007generating} and can return a pool of solutions. However, objective value (hence, near-optimality) is often the only criterion used to curate this pool. To date, only one commercial solver (IBM CPLEX) allows {the use of} some notion of diversity to curate it. We believe diversity criteria in solution pools should be more widely implemented. Additionally, and perhaps more surprisingly, none of the solvers provide this functionality for problems with only continuous variables. For problems that have mixed-integer variables, most solvers also provide the functionality to return a pool. However, the pool is populated and curated based {\blue on the integer variables only}.

To bridge this gap, we now describe the random-direction heuristic of \citet{chang1982efficient, chang1982use}, a simple, fast, and parallelizable method to generate diverse near-optimal solutions for convex optimization problems with {continuous} variables. 
Our numerical benchmarking of several MGA variants on linear optimization problems (in Appendix~\ref{ssec:litreview.netlib}) demonstrates that this method, despite its simplicity, is extremely competitive.
It generates solutions that lie on the boundary of the set of near-optimal solutions, and it can be shown that many diversity metrics lead to solutions on the boundary of {\blue that} set (see discussion in Appendix \ref{ssec:litreview.global}).
This method can be readily implemented by applied scientists and should be integrated into solvers as well. 

Formally, given a nominal optimization problem $v^\star = \min_{\bm{x} \in \mathcal{X}} \: f(\bm{x})$, we want to generate $k$ diverse solutions from the set of $\epsilon$-optimal solutions, $\mathcal{P}_\epsilon := \{ \bm{x} \in \mathcal{X} \: : \: f(\bm{x}) \leq (1+\epsilon) v^\star \}$, assuming without loss of generality that $v^\star >0$. Note that the set $\mathcal{P}_\epsilon$ corresponds to the original feasible region $\mathcal{X}$, intersected with the half-space $f(\bm{x}) \leq (1+\epsilon) v^\star$. Hence, in many cases (e.g., $f$ linear), optimizing linear functions over $\mathcal{P}_\epsilon$ can be done as efficiently as solving the original nominal optimization problem.
The algorithm takes the relative tolerance ($\epsilon$) and the number of solutions to generate ($k$) as inputs, and is described in pseudocode in Algorithm~\ref{alg:random}.
\begin{algorithm}[h] 
\caption{Random-Direction Heuristic (pseudocode)}
\label{alg:random}
\begin{algorithmic}[1]
    \Require{Suboptimality gap $\epsilon$, desired number of solutions~$k$.} 
    \State Define the set of $\epsilon$-optimal solutions, $\mathcal{P}_\epsilon := \{ \bm{x} \in \mathcal{X} \: : \: f(\bm{x}) \leq (1+\epsilon) v^\star \}$.
    \For{$i=1,\dots,k$}
        \State Generate a random cost vector $\bm{c}$ with i.i.d. standard normal entries. 
        \State Return a solution $\bm{x}_i$ that minimizes $\bm{c}^\top \bm{x}$ over the set of $\epsilon$-optimal solutions $\mathcal{P}_\epsilon$.
    \EndFor \\
    \blue \Return{$\{ \bm{x}_1,\dots,\bm{x}_k \}$}
\end{algorithmic}
\end{algorithm}

\section{Value of Diverse Near-Optimal Solutions in Practice}
\label{sec:use_cases}
We now illustrate the practical value of providing a diverse set of solutions instead of a single optimal solution, on two real-world examples with continuous decision variables: one resource allocation problem (diet problem) in agriculture and one capacity expansion/investment decision problem for industrial decarbonization.
In both settings, we show that delivering a {menu} of near-optimal policies enables adaptation to implementation frictions and model misspecifications, hence increasing the managerial value of an optimization approach.

\subsection{FeedCalculator}
\label{ssec:use_cases:feedcalc}
In this application, we are interested in determining which ingredients to use when feeding livestock. The ingredients (and their amounts) are chosen such that the feed mix meets all the nutrient requirements of the animal species that is to be fed, while minimizing the total cost of the feed mix, leading to a modern version of Stigler's diet problem \citep{stigler1945cost}.
This optimization problem has been embedded into a free mobile app, FeedCalculator, that has been downloaded over 120,000 times and is now being used by more than 10,000 farmers all over the world.\footnote{See \url{https://www.feedcalculator.org/}.} In the app, a farmer can choose between 5 different animal species, over 30 animal-specific feed norms, and over 40 different ingredients.

\begin{figure}
    \centering
    \begin{subfigure}{0.32\textwidth}
        \centering
        \includegraphics[width=\textwidth]{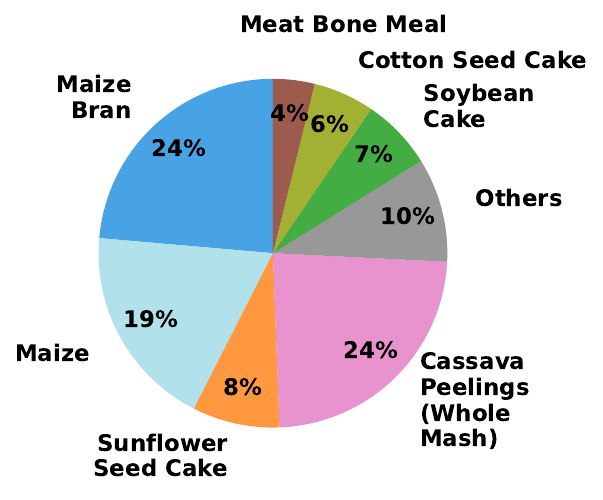}
        \caption{Optimal solution}        
        \label{fig:feed1}
    \end{subfigure}
    \hfill
    \begin{subfigure}{0.32\textwidth}
        \centering
        \includegraphics[width=\textwidth]{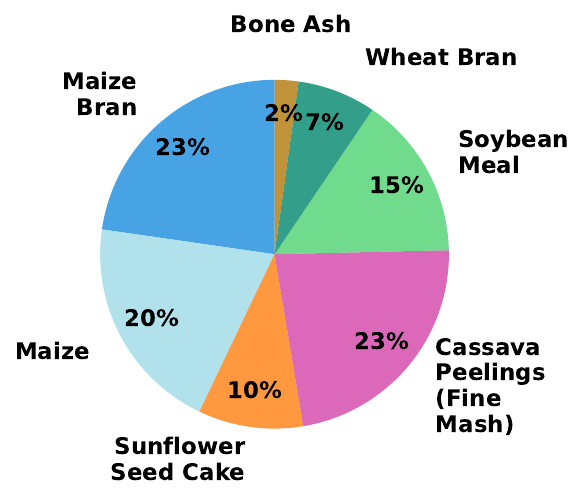}
        \caption{Alternative solution~1}        
        \label{fig:feed2}
    \end{subfigure}
    \hfill
    \begin{subfigure}{0.34\textwidth}
        \centering
        \includegraphics[width=\textwidth]{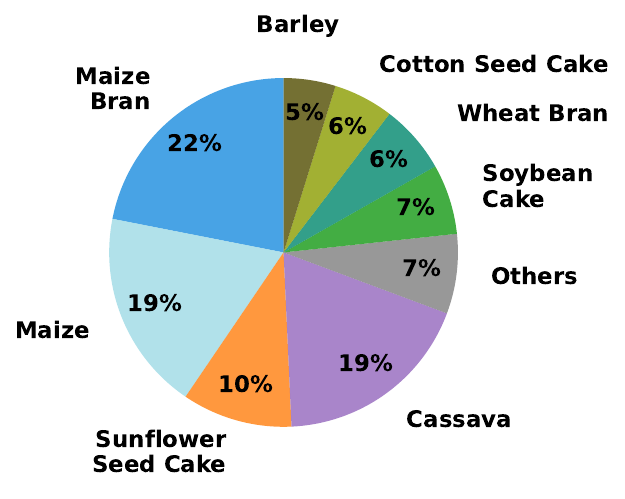}
        \caption{Alternative solution~2}        
        \label{fig:feed3}
    \end{subfigure}
    \caption{Ingredient amounts (as \% of the total feed mix) associated with the optimal solution (left panel) and two alternative near-optimal solutions (with {\blue up to} a 5\% cost increase, middle and right panels) for the FeedCalculator's diet problem.}
    \label{fig:alternative_feed_plans}
\end{figure}

As an example, we consider a use case with 26 ingredients (e.g.,~maize, barley, wheat, sunflower seeds, soybeans, etc.). For each ingredient, a decision variable is defined to represent how much of that ingredient should be included in the final feed mix.
The optimal solution to this illustrative use case is visually depicted in Figure~\ref{fig:feed1}. This solution utilizes cassava peelings, maize bran, and maize as its three main ingredients, and costs USD~$0.265/$kg of feed mix.

In practice, the model used by FeedCalculator might not be perfectly accurate. For example, the farmer may experience ingredient prices at their retail stores that are different from the ones used as inputs to the optimization model. Some ingredients might only be available at agro-dealers that are further away, so a farmer may prefer a more expensive diet if they can purchase it locally. 
Or they may find that certain feed mixes are more palatable than others.
Of course, some of these considerations could in theory be modeled and embedded into the optimization model directly. However, there are as many such practical concerns as there are end users, and designing an optimization model and an app for each individual farmer is not a scalable solution. Instead, by suggesting multiple low-cost diets that satisfy all the nutritional requirements while being reasonably different from each other in terms of composition, the app could provide a menu of alternatives to each farmer and let them pick the one that best fits their needs and operational capabilities. 

By allowing a mild cost increase ({\blue up to} 5\%, here), for example, we are able to obtain two alternative solutions (Figures~\ref{fig:feed2} and~\ref{fig:feed3}) that both achieve a cost of USD~$0.278/$kg of feed mix. 
The first alternative solution replaces the whole mash cassava peelings with fine mash, and replaces soybean cake and cotton seed cake with soybean meal and wheat bran.
The second alternative solution is quite similar to the optimal solution but replaces the cassava peelings with standard cassava.
By inspecting the optimal solution (Figure~\ref{fig:feed1}), along with the alternative solutions (Figures~\ref{fig:feed2} and~\ref{fig:feed3}), it seems that near-optimal solutions to this problem all require maize (around 22--24\% maize bran and around 20\% maize), sunflower seed cake (8--10\%), and about 19--24\% of cassava-related ingredients as major components. However, by generating alternative solutions, we (and, more importantly, the farmers) realize that there is nonetheless some flexibility in the form of the cassava-related ingredients to include (whole mash, fine mash, or plain) as well as in the composition of the remaining 20--25\% of the diet. By communicating several solutions instead of one, the value of optimization switches from a take-it-or-leave-it recommendation to insights about which ingredients should be fundamental constituents of the diet and which ones could be substituted (and how).

\FloatBarrier
\subsection{Industrial decarbonization} \label{ssec:use_cases.hydrogen}
Our second real-world application concerns the optimization of decarbonization pathways for an energy-intensive industry cluster in the Netherlands. 
We refer to~\citet[pp.~14--17]{ispt_2024} and \citet{starreveld2024robustness} for more details regarding the model.
In summary, three industrial sites are modeled in detail at the process-unit level. These sites produce fertilizer, oil products, and various other chemical products.
For the purpose of anonymity, we only display aggregate data for the cluster as a whole.

The industry cluster requires large amounts of energy, which is currently primarily provided through carbon-emitting fossil fuels (for reference, approximately 9.5 million tons of CO$_2$ was emitted by the cluster in 2020).
In accordance with the Dutch government's climate goals~\citep{rijksoverheid_2019}, the carbon emissions from this industry cluster must be reduced by 55\% (relative to 1990 emission levels) by 2030 and entirely eliminated by 2050. 
There is an additional pressure to reduce carbon emissions in the form of a carbon emission tax, which is assumed to increase over time.

For the industrial sites, there are three primary options for reducing their carbon emissions:~(i)~hydrogen usage, (ii)~electrification, and (iii)~carbon capture and storage~(CCS).
Additionally, the model accounts for the surrounding infrastructure in the region. Via investment in infrastructure, the electricity grid can be expanded, new hydrogen pipelines can be built, and existing natural gas pipelines can be retrofitted to transport hydrogen.
An optimization model is used to support long-term strategic decisions regarding the decarbonization pathway for each industrial site, as well as the relevant infrastructure for the region, over the period 2025--2050.
The model includes $160\mathord{,}213$ variables (of which $4\mathord{,}929$ are integer) and $158\mathord{,}646$ constraints.
The optimal investment decisions for 2025--2030 from this model are summarized in the left column group of Table~\ref{tab:energy:sols} and this solution achieves an objective (total discounted profit) of 21.4 billion euros.

\begin{table}[t]
\centering
\caption{Three capital expenditure strategies (in millions of euros) over the 2025--2030 period for the decarbonization pathway problem, including the optimal strategy (left column group) and two alternative strategies (within 1\% of the optimal objective value, middle and right column groups).}
\label{tab:energy:sols}

\resizebox{\textwidth}{!}{%
\begin{tabular}{l
cccccc@{\hspace{2.4em}}
cccccc@{\hspace{2.4em}}
cccccc}
& \multicolumn{6}{c}{\textbf{Optimal solution}}
& \multicolumn{6}{c}{\textbf{Alternative solution 1}}
& \multicolumn{6}{c}{\textbf{Alternative solution 2}}
\\
\cmidrule(l{4pt}r{28pt}){2-7}
\cmidrule(l{0pt}r{28pt}){8-13}
\cmidrule(l{0pt}r{0pt}){14-19}
&
2025 & 2026 & 2027 & 2028 & 2029 & 2030
&
2025 & 2026 & 2027 & 2028 & 2029 & 2030
&
2025 & 2026 & 2027 & 2028 & 2029 & 2030
\\
\cmidrule(l{4pt}r{28pt}){2-7}
\cmidrule(l{0pt}r{28pt}){8-13}
\cmidrule(l{0pt}r{0pt}){14-19}
Hydrogen
&
1800 & & & & & &
1800 & & & & & &
1800 & & & & & \\

Electrification
&
70 & & 30 & & & 50 &
70 & & 30 & & & 50 &
70 & & 30 & & & 40 \\

CCS
&
& & & & & &
& & & & & 188 &
& & & & & \\

Infrastructure
&
42 & & & & & 1 &
50 & 8 & 17 & 38 & 36 & 46 &
71 & 15 & 41 & 39 & 29 & 108 \\

\cmidrule(l{4pt}r{28pt}){2-7}
\cmidrule(l{0pt}r{28pt}){8-13}
\cmidrule(l{0pt}r{0pt}){14-19}
\end{tabular}
}
\end{table}

Presenting only \emph{the} optimal solution to the stakeholders in the cluster would give the misleading impression that this is the only option. 
In particular, this pathway does not involve any investment in carbon capture and storage technologies and involves modest investment in regional infrastructure over the next five years.
By applying Algorithm~\ref{alg:random} 
(and tolerating {\blue at most} a {1\%} decrease in total discounted profit), we find alternative decarbonization pathways (displayed in the middle and right column groups of Table~\ref{tab:energy:sols}) that achieve a comparable objective value (21.2 billion euros), yet involve much higher levels of investment in the regional infrastructure over the coming five years.
Investment in CCS could also be an additional lever, although no solution invests in CCS before 2030.
While investment in hydrogen usage and electrification seems unavoidable, the degree to which this industry cluster should invest in CCS or in the surrounding infrastructure appears to be a significant degree of freedom. In particular, the alternative solutions depicted in the middle and right column groups of Table~\ref{tab:energy:sols} may be preferred by some decision-makers 
as these solutions would lead to a more robust and resilient energy infrastructure for the region, or because they involve more regular investments in the surrounding infrastructure. 

In other words, using optimization to generate a single optimal solution can be counterproductive for practical impact. It does not provide decision-makers with insights about the relevant trade-offs they are facing. Instead, it seems to dictate a single path to action that decision-makers are expected to follow. In practice, this may lead to managers blindly following the solutions produced by the optimization model without using their critical thinking, or to leaders discarding recommendations from analytics-based approaches altogether, two undesirable outcomes. On the other hand, generating several diverse near-optimal solutions empowers decision-makers. It helps them identify the investment decisions that seem unavoidable as well as those about which the optimization model is indecisive, so they can focus their judgment and experience on the latter cases.

\FloatBarrier
\section{Call for Action and Research} 
\label{sec:conclusion}
Generating a range of high-quality alternatives, {\blue a problem} first acknowledged by the field {\blue forty years ago} \citep{brill1979optimization}, {\blue still holds incredible value today.}  
It can enable decision-makers to explore trade-offs, accommodate contextual constraints, and make more informed and robust decisions. 
Yet, its adoption in the practice-based OM research literature has remained limited, and confined to a few adjacent application areas, namely public-sector planning~\citep{brill1979optimization, zechman2007generating, rosenberg2015blended} and energy-related applications~\citep{decarolis2011using,berntsen2017ensuring,price2017modelling,lombardi2020policy}.

Our case studies provide contemporary examples showing that generating a diverse set of near-optimal solutions is achievable with existing methods and practically useful, even for problems with continuous variables only.
For example, FeedCalculator is going to implement the random-direction method presented in Section~\ref{ssec:use_cases:feedcalc} in its app.

In addition to its practical relevance, we also believe that the problem of generating diverse near-optimal solutions provides a range of research opportunities for the OM community.

\paragraph{Defining diversity} In order for the menu of solutions or policies to offer true \emph{alternatives}, we intuitively need these solutions to be sufficiently different from one another, i.e., diverse. How to formally define `diversity' remains an open question.
Several metrics have been used in the literature (see Appendix \ref{ssec:litreview.math}). 
However, the choice of the metric is mostly ad hoc and the implications of using one metric instead of another are largely unexplored. \citet{danna2009select}, for example, observe that most metrics proposed for binary variables are not scale-invariant, which may limit their applicability to integer or continuous decisions.
We believe a more systematic and axiomatic construction of diversity measures could be of interest. 

A more fundamental question is whether diversity of a set of solutions can be measured by using the decision variables of the optimization problem only or whether it requires information about the operational context.
A canonical example is facility location. Potential sites are represented as binary decision variables in the optimization model. 
However, comparing two binary encodings does not convey whether the selected sites are geographically proximate or widely separated. 
For OM problems, there is an opportunity to integrate problem-specific context and side information into the definition and generation of diverse alternatives.

\paragraph{Assessing the impact of proposing alternatives} {\blue One} rationale for generating multiple near-optimal solutions instead of a single {\blue optimum} is to offer flexibility to the decision-maker and to increase adherence to the recommendation as well as system performance. There is a rich {OM} literature on the adherence of human decision-makers to algorithmic recommendations, focusing on understanding the mechanisms driving nonadherence or partial adherence \citep{dietvorst2015algorithm,dietvorst2018overcoming}, increasing adherence to the proposed solution \citep{sun2022predicting,caro2023believing}, or accounting for adherence when computing the recommendation \citep{grand2024best}. These works, however, mostly focus on systems where a single recommendation is made. In line with the original practical motivation of \citet{brill1990mga}, future research could validate empirically the effectiveness of suggesting multiple solutions in broader operations contexts, and investigate the impact of design decisions (such as the number of alternatives shown, the degree of diversity) on performance, adherence, and human confidence in the model. 

\paragraph{Effectively communicating about multiple solutions} As advocated by \citet{brill1990mga}, offering alternatives can reduce some cognitive biases that emerge when presenting a single solution, such as anchoring or cognitive myopia. On the other hand, a menu of options can be overwhelming, and lead to choice overload and decision paralysis \citep{iyengar2000choice}. The OM literature has been studying this paradox in the context of decision support systems like Electronic Health Records \citep[e.g.,][]{laker2018quality} or customer choice in online retail \citep{long2025choice,aparicio2025choice}.
Future research could investigate how to extract and communicate valuable information from a set of diverse near-optimal solutions and which strategies to implement to avoid information overload. Large language models could serve as a foundation for more interactive interfaces, as they are increasingly being used to assist model formulation and auditing by problem experts \citep{li2023large,ahmaditeshnizi2024optimus,huang2025orlm,chen2025optichat}.

\paragraph{Algorithms for generating diverse near-optimal solutions}
As argued in this note, the problem of generating diverse near-optimal solutions for problems with continuous variables has received less methodological attention than problems with discrete variables.
While a random-direction heuristic already shows strong empirical performance, there are opportunities to further improve its scalability and performance, for example, by leveraging parallelization or rejection sampling. 
For some algorithms like the simplex method, the generation of diverse near-optimal solutions could also be embedded into the optimization algorithm directly instead of the current two-stage process. 

For problems with discrete decision variables, many methods can be directly integrated into a branch-and-bound procedure and are implemented in available solvers \citep[e.g.,][]{danna2007generating,ahanor2023diversitree}. However, exact optimization can be computationally prohibitive, and heuristic or metaheuristic methods are often employed. Prominent examples include vehicle routing, assembly line balancing, and crew scheduling.
Practitioners often generate multiple near-optimal solutions by trying different algorithm configurations. These practices, however, are not designed for diversity.
A significant research challenge lies in enhancing these heuristics to systematically produce not just high-quality, but also diverse near-optimal solutions. For certain fundamental problems, such as the shortest path problem, algorithms exist to generate the $K$-best solutions \citep{byers1984determining}; however, these algorithms are computationally expensive and are not guaranteed to yield meaningful diversity.

\paragraph{Diverse solutions as a proxy for solving hard optimization problems} 
Finally, there are cases where certain aspects of a problem can be formulated mathematically but make the problem computationally intractable. In these situations, generating diverse near-optimal solutions of a simplified model can be used as a way to generate good solutions to the more realistic one. 

For example, \citet{bertsimas2019optimizing} optimize all the public schools' start times and bus routes in the Boston area by generating multiple solutions for the single-school problems and combining them. \citet{delarue2026algorithmic} build an interactive optimization tool for policymakers of the San Francisco Unified School District to let them explore different feasible solutions and elicit their underlying preferences. Instead of re-solving the optimization problem at each change made by the user, they generate 1,000 diverse near-optimal solutions to a nominal problem {\blue offline} and approximately solve the user's problem by {\blue dynamically} searching through these 1,000 solutions.
In another context, \citet{den2025optimizing} solve a non-linear routing problem to optimize the collection of plastic waste in the ocean by generating diverse solutions (via geographical clustering in their case) from a linear relaxation of the problem.
This two-step approach is generically applicable in strategic or investment decision settings (e.g., capacity dimensioning), where, in addition to investment cost, we need to account for future operational cost: we can use a simplified model of operations to generate diverse near-optimal strategic/investment decisions and then evaluate them on a more elaborate model or a simulation model, or have them reviewed by human experts.

{\blue
An important research question is under which conditions structural diversity among near-optimal solutions of a simplified model translates into better coverage of high-quality solutions for the original problem. Developing methods that exploit this relationship and establishing performance guarantees for the resulting two-stage approaches offer promising research directions for OM.}

{\blue \paragraph{Conclusion}
Optimization can efficiently identify solutions that achieve specified goals and quantify trade-offs between conflicting objectives. However, optimization models may fail to be used in practice when their solutions do not account for unmodeled considerations, reflect local stakeholder priorities, or offer sufficient flexibility. 
Presenting a curated set of structurally different, high-quality solutions can shift the conversation from a take-it-or-leave-it recommendation to one in which stakeholder judgment is both welcome and needed. 
We invite OM researchers to consider diverse near-optimal solutions not only as a way to increase the impact of optimization in practice, but also as a promising direction for future research. Determining when solution diversity is beneficial, how to define meaningful diversity for a given problem context, and how to present alternatives in ways that support judgment rather than overwhelm decision-makers remain open questions.
}

\section*{Acknowledgments}
We would like to express our sincere gratitude to Georgia Perakis for her thoughtful feedback on an earlier version of this note, as well as to the anonymous associate editor and reviewer for their constructive comments. B. Song acknowledges the support of LBS Research and Materials Development Fund (grant RAMD 8741).

\appendix
\section{Review and Numerical Assessment of Methods} \label{sec:litreview}
In this section, we provide a self-contained and focused review of the available methods for generating diverse near-optimal solutions. After formulating the problem mathematically (Appendix \ref{ssec:litreview.math}), we review the methods proposed and used in the existing literature {(Appendix \ref{ssec:litreview.review})}, and numerically benchmark them {(Appendix \ref{ssec:litreview.netlib})}. 
A variety of these methods have been proposed across different application domains adjacent to optimization and operations management, without receiving a clear methodological treatment. One of our objectives is to provide a structured description of the most practical methods, to foster wider adoption and motivate new methodological work. 

\subsection{Mathematical formulation} \label{ssec:litreview.math}
To frame the discussion, let us consider an optimization problem of the form 
$$v^\star = \min_{\bm{x} \in \mathcal{X}} \: f(\bm{x}).$$ 
In this note, we are particularly interested in continuous decision variables in high dimensions, as most of the active literature focuses on discrete decisions \citep[e.g.,][]{danna2007generating,danna2009select,petit2019enriching,ahanor2023diversitree,viens2025extracting}. 
Instead of fixating on an optimal solution to the problem above, 
near-optimal solutions are often as desirable in practice. We denote the set of $\epsilon$-optimal solutions as $\mathcal{P}_\epsilon := \{ \bm{x} \in \mathcal{X} \: : \: f(\bm{x}) \leq (1+\epsilon) v^\star \}$ with $\epsilon \geq 0$.
As we will review in this section, many of the existing methods need to solve linear optimization problems over $\mathcal{P}_\epsilon$. Therefore, they require assumptions on $\mathcal{X}$ and $f$ that make these optimization problems tractable, e.g., that both $f$ and $\mathcal{X}$ are conic-representable. In particular, when $\mathcal{X}$ is polyhedral and $f(\bm{x})$ is linear (as is the case in our numerical benchmarking in Appendix \ref{ssec:litreview.netlib}), then $\mathcal{P}_\epsilon$ is also polyhedral. 

As shown in~\citet{skaf2010techniques}, even when $\epsilon$ is small, the set $\mathcal{P}_\epsilon$ could be ``much larger than one might expect''.
In such cases, providing a single optimal solution fails to reflect the richness of near-optimal solutions that could be of equivalent practical quality. On the other hand, providing the entire set $\mathcal{P}_\epsilon$ (or the list of all its vertices in the case of continuous decision variables) would be impractical---see, e.g.,  \citet{dyer1977algorithm,byers1984determining,lee2000recursive,pedersen2021modeling} for attempts at enumerating all (near-)optimal solutions. Therefore, a reasonable strategy is to return a finite number ($k$) of solutions from $\mathcal{P}_\epsilon$, $\bm{x}_1, \dots, \bm{x}_k$, that are sufficiently different from one another to offer real alternatives to the decision-maker. Formally, we shall measure how different these solutions are from one another by computing some measure of diversity, $D(\bm{x}_1, \dots, \bm{x}_k)$, such as
\begin{itemize}
    \item the average pairwise distance $\displaystyle D_{\texttt{avg}}(\bm{x}_1,\dotsc,\bm{x}_k) = \dfrac{2}{k(k-1)} \sum_{i < j} \lVert \bm{x}_j - \bm{x}_i \rVert$, 
    \item or the minimum pairwise distance $\displaystyle D_{\texttt{min}}(\bm{x}_1,\dotsc,\bm{x}_k) = \min_{i < j} \lVert \bm{x}_j - \bm{x}_i \rVert$,
\end{itemize}
where $\| \cdot \|$ could denote any norm. Typical choices include the Euclidean ($\ell_2$) norm ($\| \bm{x} \|_2 = \sqrt{\sum_{i} x_i^2}$), weighted Euclidean norm ($\| \bm{x} \|_{\bm{w}} = \sqrt{\sum_{i} w_i x_i^2}$ for some fixed weights $\bm{w} > 0$), or the $\ell_1$ norm ($\| \bm{x} \|_1 = \sum_{i} |x_i|$). For binary vectors, the $\ell_1$ norm coincides with the Hamming distance: $\| \bm{x} - \bm{y} \|_1 = \sum_{i} |x_i - y_i| = \sum_i \bm{1}(x_i \neq y_i)$, where the last equality holds when $x_i,y_i \in \{0,1\}, \forall i$. For mixed-integer variables, a different norm could be used for the continuous and the integer coordinates, respectively. Note that, for generic integer or continuous variables, these diversity metrics are not scale-invariant \citep[see][for a discussion]{danna2009select}. Whether diversity metrics should be scale invariant, how they should be scaled, and how the scaling impacts the downstream optimization problem remain largely open questions. 
See~\citet{danna2009select, parreno2021measuring} for a discussion on diversity measures. For simplicity, we use the Euclidean distance {in our numerical experiments} but alternative distances  could be more relevant in specific contexts. 
At a high level, $D_{\texttt{avg}}$ captures the breadth of the set of options $\{ \bm{x}_1,\dotsc,\bm{x}_k \}$, while $D_{\texttt{min}}$ captures a degree of separation between the different policies. 

\subsection{Review of existing approaches} \label{ssec:litreview.review}
We now review the available methods from the current literature, with a focus on continuous decision variables.
\subsubsection{Optimizing for diversity directly} \label{ssec:litreview.global}
Given a measure of diversity $D$, finding $k$ diverse near-optimal solutions can itself be formulated as an optimization problem:
\begin{align}
    \max_{\bm{x}_1,\dots,\bm{x}_k \in \mathcal{P}_\epsilon} \: D(\bm{x}_1, \dots, \bm{x}_k). \label{eqn:max.diversity}
\end{align}

If the set $\mathcal{P}_\epsilon$ is finite and can be explicitly enumerated, then \eqref{eqn:max.diversity} corresponds to finding $k$ elements out of a finite set that maximize diversity, and it can often be formulated as a binary optimization problem \citep{glover1998heuristic,danna2009select,parreno2021measuring}. 

In general, Problem \eqref{eqn:max.diversity} can be notoriously hard for at least two reasons: First, the dimension of the problem is $k$ times the dimension of the original problem.
Second, the objective function $D$ is usually not concave. In fact, for decision variables in $\mathbb{R}^n$, $D_{\texttt{avg}}$ is convex and $D_{\texttt{min}}$ is neither convex nor concave. 

To address the first difficulty, most of the existing methods (which we review in Section~\ref{ssec:litreview.mga}) proceed sequentially. Starting from $\bm{x}_1=\bm{x}^\star$, an optimal solution to the original optimization problem, they construct $\bm{x}_2$ to maximize $D(\bm{x}_1,\bm{x}_2)$, and then $\bm{x}_3$, etc.
Regarding concavity, they often use proxy (linear) objectives at each iteration instead of a formal diversity metric $D$.

It is important to note that solutions of Problem \eqref{eqn:max.diversity} often lie on the boundary of $\mathcal{P}_\epsilon$. When a convex measure like $D_{\texttt{avg}}$ is used, for example, then optimal solutions are necessarily on the boundary of $\mathcal{P}_\epsilon$. On the other hand, even the use of non-convex measures like $D_{\texttt{min}}$ is likely to generate solutions on the boundary, even for low-dimensional problems. 
Suppose, for example, that $\mathcal{P}_\epsilon$ is a line segment. For $k=2$, $D_{\texttt{min}}$ returns the two endpoints of the segment. For $k = 3$, $D_{\texttt{min}}$ returns the two endpoints and the point in the middle. In general, there exists a threshold $K$ such that, for all $k \leq K$, solutions of \eqref{eqn:max.diversity} with $D_{\texttt{min}}$ as the diversity metric lie on the boundary of $\mathcal{P}_\epsilon$. To illustrate how large $K$ can be as a function of the ambient dimension $n$, we use results from coding theory in Appendix \ref{sec:a.dmin} to provide a lower bound on $K$ in the special case where $\mathcal{P}_\epsilon$ is a ball.

\subsubsection{Modeling to Generate Alternatives (MGA)} \label{ssec:litreview.mga}
The term ``Modeling to Generate Alternatives''~(MGA), first proposed by~\citet{brill1979optimization}, describes a class of methods that are designed to explore the set $\mathcal{P}_\epsilon$. At a high level, MGA algorithms construct the set $\{\bm{x}_1,\dots,\bm{x}_k\}$ iteratively, starting at $\bm{x}_1 = \bm{x}^\star$ and computing $\bm{x}_i$, $i=2,\dots,k$ as the solution of a new linear optimization problem over $\mathcal{P}_\epsilon$:
\begin{align} \label{eqn:mga.subpb}
    \bm{x}_i \in \arg\min_{\bm{x} \in \mathcal{P}_\epsilon}\: \bm{c}^{(i)\top} \bm{x} ,
\end{align}
where $\bm{c}^{(i)}$ is a new cost vector to be specified by the user. 
While MGA has gained traction in public-sector planning~\citep{brill1979optimization, zechman2007generating, rosenberg2015blended} and energy-related applications~\citep{decarolis2011using,berntsen2017ensuring,price2017modelling,lombardi2020policy}, to the best of our knowledge, its popularity has yet to be extended to other application domains where optimization models are widely used.
Following the taxonomy of \citet{lau2024measuring}, we now describe three broad families of methods to choose the directions $\bm{c}^{(i)}$.

\paragraph{Hop, Skip, and Jump (HSJ)} \citet{brill1982modeling} propose the ``Hop, Skip, and Jump'' method where, at each iteration $i=2,\dots,k$, $\bm{c}^{(i)}$ is a binary vector such that $c^{(i)}_j = 1$ if $x_{i-1,j} \neq 0$, and $0$ otherwise. 
Note that the HSJ method can cycle, i.e., we can have $\bm{x}_i = \bm{x}_j$ for some $j < i$, and HSJ will not be able to provide any new solution as soon as cycling happens \citep[as acknowledged by][]{brill1982modeling}. 
Furthermore, note that the search directions~$\bm{c}^{(i)}$ always point towards the origin~$\bm{0}$.

\paragraph{Random} Alternatively, we can sample the directions $\bm{c}^{(i)}$ at random, e.g., by sampling independently $c^{(i)}_j \sim \mathcal{U}([-1,1])$ or  $c^{(i)}_j \sim \mathcal{N}(0,1)$. \citet{berntsen2017ensuring} is typically cited as the first paper to apply this approach to energy systems, although the earliest description of the HSJ approach with a random objective we could find is \citet{chang1982efficient, chang1982use}. When using the normal distribution for the coordinates of $\bm{c}^{(i)}$, this random strategy can be interpreted as sampling the extreme points of $\mathcal{P}_\epsilon$ at random, with probability proportional to the angle of the normal cone at each extreme point. Compared with HSJ, the method has the additional benefit of being fully parallelizable.

\paragraph{Variable min/max~(VarMM)} Proposed by~\citet{trutnevyte2012context}, the variable min/max (VarMM) method also generates random directions by sampling $c^{(i)}_j \sim \mathcal{U}(\{-1,0,1\})$. 
VarMM is also parallelizable.

\citet{lau2024measuring} propose a combination of both the Random and VarMM methods, which we will refer to as {\bf Combo}. Trying to leverage the strengths of both methods, namely the broad exploration of Random and the extreme directions generated by VarMM, Combo generates a proportion of the candidate solutions using Random and the remaining ones using VarMM, in predefined proportions.

We acknowledge a fourth family of methods named ``Modeling All Alternatives'' and originally proposed by \citet{pedersen2021modeling}. However, we omit these methods from our numerical evaluation due to their high computational cost when applied to large-scale problems~\citep[as reported by][]{lau2024measuring}.

\citet{lau2024measuring} numerically compare the performance of HSJ, Random, VarMM, and Combo on low-dimensional ($n \leq 100$) randomly generated linear optimization problems and one capacity expansion problem. 
This appendix extends these efforts by evaluating the same methods (and some additional ones) on a variety of problems from the NETLIB repository \citep{NETLIB2024}. 

\subsubsection{Optimization-enhanced MGA approaches} \label{ssec:litreview.opt}
MGA approaches generate solutions by solving a sequence of linear optimization problems \eqref{eqn:mga.subpb}. However, the directions $\bm{c}^{(i)}$ are not explicitly informed by any formal measure of diversity. 
Instead, we can find the directions $\bm{c}^{(i)}$ based on the gradient of the diversity metric used. This is a modest extension of the MGA search process.

Formally, for computing $\bm{x}_i$, we define $d(\bm{x}) = D(\bm{x}_1,\dots,\bm{x}_{i-1},\bm{x})$, {the diversity of the set $\{\bm{x}_1,\dots,\bm{x}_{i-1}\} \cup \{ \bm{x} \}$} and set $\bm{c}^{(i)} = \nabla d(\bm{x}_c)$, i.e., the gradient of $d$ at~$\bm{x}_c$, which we take to be the analytic center of $\mathcal{P}_\epsilon$. The intuition for this approach is that the gradient indicates the steepest direction for the function $\bm{x} \mapsto d(\bm{x})$, i.e., the direction with the highest marginal increase. Hence, going as far as possible in this direction (i.e., by solving $\max_{x} \bm{c}_i^\top \bm{x}$) could potentially lead to a point $\bm{x}_i$ with high $d(\bm{x}_i) = D(\bm{x}_1,\dots,\bm{x}_{i-1},\bm{x}_i)$ value. This approach applies to any metric for which gradients (at $\bm{x}_c$) can be defined and computed.

Alternatively, each iteration aims to solve a convex maximization problem.
\citet{starreveld2026thesis} proposes to use approximate solutions of this problem (instead of only a local gradient of the objective function) to define a new search direction  $\bm{c}^{(i)}$.

\subsubsection{Space-filling design of experiments}
The literature on space-filling design of experiments also offers strategies for generating a dispersed set of points in a prescribed region, using Latin hypercube sampling or low-discrepancy sequences \citep[see, for example,][]{joseph2016space}.
However, these methods often require that the design region is, or can be mapped to, a simple, box-shaped domain~\citep{husslage2011space}, which is not the case for the near-optimal region~$\mathcal{P}_{\epsilon}$ in general.
Some approaches \citep[e.g.,][]{stinstra2003constrained,wu2019space} do not have this requirement, but they are considered to be computationally intractable in high dimensions. 
For example, the designs available online are limited to problems with at most ten dimensions.\footnote{See \url{http://www.spacefillingdesigns.nl/}.}

\subsubsection{Tree-based methods for integer decisions} \label{ssec:litreview.mio}
As mentioned in the introduction, the methodological literature on generating diverse near-optimal solutions has been more active recently for (mixed-)integer optimization (MIO) problems than for continuous ones. Methods for generating diverse near-optimal solutions in this context are typically designed as part of a branch-and-bound tree, which makes them hard to generalize to problems with continuous variables only.

The \texttt{OneTree} algorithm of~\citet{danna2007generating} proposes a modified branch-and-bound procedure to keep high-quality solutions and near-optimal nodes in memory while solving the MIO problem. 
{In this approach, the search process used to explore the solution space (and iteratively discover new feasible solutions) is the same as the one designed for solving the nominal optimization problem. The only difference is that a larger set of solutions is retained in memory. For this reason, the solution discovery process is rather ad hoc and the quality of the pool depends on the branching and node-selection rule used. Nonetheless, because it minimally disrupts the traditional branch-and-bound/cut procedure,}
this approach is implemented in {many} solvers. Table \ref{tab:solver.pool} provides a short summary of popular solvers and whether they provide the option to return such a `solution pool'. However, the main criterion for keeping a solution in the pool remains objective value and, to date, only CPLEX allows the use of diversity as a criterion to filter the solution pool (via the \texttt{SolnPoolReplace} parameter). We encourage more mixed-integer optimization solvers to expose diversity metrics as user-configurable options for their solution pool filtering strategy.  
When maintaining a pool of near-optimal diverse solutions, exact and heuristic selection methods \citep{glover1998heuristic,danna2009select} can be implemented to retain a subset of solutions that maximizes diversity. 
The \texttt{DiversiTree} algorithm of \citet{ahanor2023diversitree} goes one step further and incorporates diversity-aware branching heuristics. {We refer to \citet{ahanor2023diversitree} for a numerical comparison of the diversity of the solution pool depending on the node-selection rule used during the branch-and-bound process.}
Finally, there exist tailored methods designed for specific combinatorial problems like facility location \citep{church2020generating}, as well as post-processing steps proposed to generate diverse near-optimal solutions \citep{petit2019enriching,viens2025extracting}. 

While originally designed for problems with continuous variables, the MGA approach could naturally be extended to the (mixed-)integer case. Conceptually, it involves solving problems of the form $\max_{\bm{x} \in \mathcal{P}_\epsilon} \; \bm{c}^\top \bm{x} $, and could be readily applied (at the expense of computational time) to the case where some coordinates of $\bm{x}$ are discrete. To the best of our knowledge, these ideas have not been formally proposed nor properly compared against the \texttt{OneTree} (let alone the \texttt{DiversiTree}) approach. However, we should keep in mind that the \texttt{OneTree} approach allows the generation of multiple near-optimal solutions while solving the focal optimization problem, at little additional computational cost. 

For mixed-integer problems solved with Benders' decomposition, \citet{viens2025extracting} propose to combine solvers' capability to generate multiple near-optimal discrete solutions to the master problem with MGA approaches to generate diverse second-stage variables (for each first-stage solution). We believe similar ideas combining strategies for continuous and discrete variables, respectively, should receive more attention in the future.

\begin{table}
\centering
\small
\caption{Review of the `Solution pool' functionality implemented for (mixed-)integer optimization problems by popular solvers (top half: commercial; bottom half: open-source).} \label{tab:solver.pool}
\begin{tabular}{lllll}
\toprule 
Solver & Version & Solution pool (Y/N) & Diversity as pool criterion (Y/N) &  \\
\midrule
Gurobi & 13.0 & Y &
N 
&
\href{https://docs.gurobi.com/projects/optimizer/en/current/features/solutionpool.html}{[Link]} \\

IBM CPLEX & 22.1.2 & Y &
Y 
&
\href{https://www.ibm.com/docs/en/cofz/22.1.2?topic=solutions-diversity-filters}{[Link]} \\

FICO Xpress & 2025-03 & Y &
N 
&
\href{https://www.fico.com/fico-xpress-optimization/docs/dms2025-03/solver/optimizer/mipsolpool/HTML/chapter1.html}{[Link]} \\

Cardinal Optimizer & 8.0 & Y &
N 
&
\href{https://guide.coap.online/copt/en-doc/solutionpool.html}{[Link]} \\

MOSEK & 11.1.3 & N &
&
\href{https://docs.mosek.com/latest/pythonfusion/accessing-solution.html}{[Link]} \\
\midrule
SCIP & 10.0.0 & Y &
N 
&
\href{https://www.scipopt.org/}\newline
\href{https://www.scipopt.org/doc/html/PARAMETERS.php}{[Link]} \\

COIN-OR CBC & (online docs) & N & &
\href{https://github.com/coin-or/Cbc/blob/master/examples/inc.cpp}{[Link]} \\

Google OR-Tools (MathOpt / CP-SAT) & 9.15.6755 & Y &
N 
&
\href{https://developers.google.com/optimization/reference/python/math_opt/solve_parameters}{[Link]} \\

GLPK & 5.0 & N &
&
\href{https://lists.gnu.org/archive/html/info-gnu/2020-12/msg00010.html}{[Link]} \\

HiGHS & 1.12.0 & N & &
\href{https://ergo-code.github.io/HiGHS/stable/options/definitions/}{[Link]} \\

\bottomrule
\end{tabular}
\end{table}

\subsection{Numerical benchmarking} \label{ssec:litreview.netlib}
We now evaluate the methods presented in this section on 20 instances from the NETLIB library \citep{NETLIB2024}, a public repository of linear {(continuous)} optimization problems including transportation, production planning, and resource allocation problems. Details on these instances can be found in Table~\ref{tab:NETLIB_instances}. For each instance, we set $\epsilon=0.1$ to define $\mathcal{P}_\epsilon$ and we evaluate the methods for $k\in\{2,3,5,10\}$. We are particularly interested in $k\leq 10$, since it is difficult for humans to compare more than 10 solutions. 

\begin{table}
\centering
\footnotesize
\caption{List of the 20 NETLIB instances used in our numerical experiments. {All decision variables are continuous.}}
\label{tab:NETLIB_instances}
\begin{tabular}{lcccc}
Instance Name & \# Variables & \# Constraints &  \# Ineq. Constraints & \# Eq. Constraints \\ \midrule
AFIRO & 32 & 60 & 52 & 8 \\
KB2 & 41 & 94 & 78 & 16 \\
SHARE2B & 79 & 176 & 163 & 13 \\
SCAGR7 & 140 & 270 & 186 & 84 \\
GROW7 & 301 & 722 & 582 & 140 \\
CAPRI & 353 & 742 & 584 & 158 \\
SCTAP1 & 480 & 781 & 661 & 120 \\
SCAGR25 & 500 & 972 & 672 & 300 \\
GROW15 & 645 & 1546 & 1246 & 300 \\
SCSD1 & 760 & 838 & 761 & 77 \\
GROW22 & 946 & 2267 & 1827 & 440 \\
FIT1D & 1026 & 2077 & 2076 & 1 \\
SCSD6 & 1350 & 1498 & 1351 & 147 \\
QAP8 & 1632 & 2545 & 1633 & 912 \\
FIT1P & 1677 & 2704 & 2077 & 627 \\
SHELL & 1775 & 2429 & 1645 & 784 \\
SCTAP2 & 1880 & 2971 & 2501 & 470 \\
SCTAP3 & 2480 & 3961 & 3341 & 620 \\
SCSD8 & 2750 & 3148 & 2751 & 397 \\
NESM & 2923 & 5182 & 4527 & 655 \\ \bottomrule
\end{tabular}
\end{table}

We compare six methods: HSJ, Random, VarMM, Combo with $75\%$ VarMM--$25\%$ Random \citep[as recommended by][]{lau2024measuring}, Gradient (described in Section~\ref{ssec:litreview.opt}), and SeqConv \citep{starreveld2026thesis}.
For the randomized methods, Random, VarMM, and Combo, we perform $N=50$ repetitions, using different random seeds, for each problem instance, and report average performance metrics over these $N$ replications.

We evaluate the performance of each method by reporting the average pairwise distance $D_{\texttt{avg}}$, the minimum pairwise distance $D_{\texttt{min}}$, and computational time (in seconds). For $D_{\texttt{avg}}$ and $D_{\texttt{min}}$, to properly compare values across different instances (in particular, instances of different dimensions), we normalize the values by the average performance of the Random method, for each instance and each value of $k$. We do not apply any other scaling of the diversity metrics.

All computational experiments were performed using Julia v1.10.10 and Gurobi Optimizer v12.0.2 on an AMD EPYC 7763 64-core processor (32 physical cores, 64 logical processors). 
For each experiment, Julia was configured with 1 thread, BLAS was set to use 4 threads, and Gurobi was configured to use 4 threads.

\begin{figure}
    \centering
    \begin{subfigure}{.7\textwidth}
  \centering
  \includegraphics[width=\textwidth]{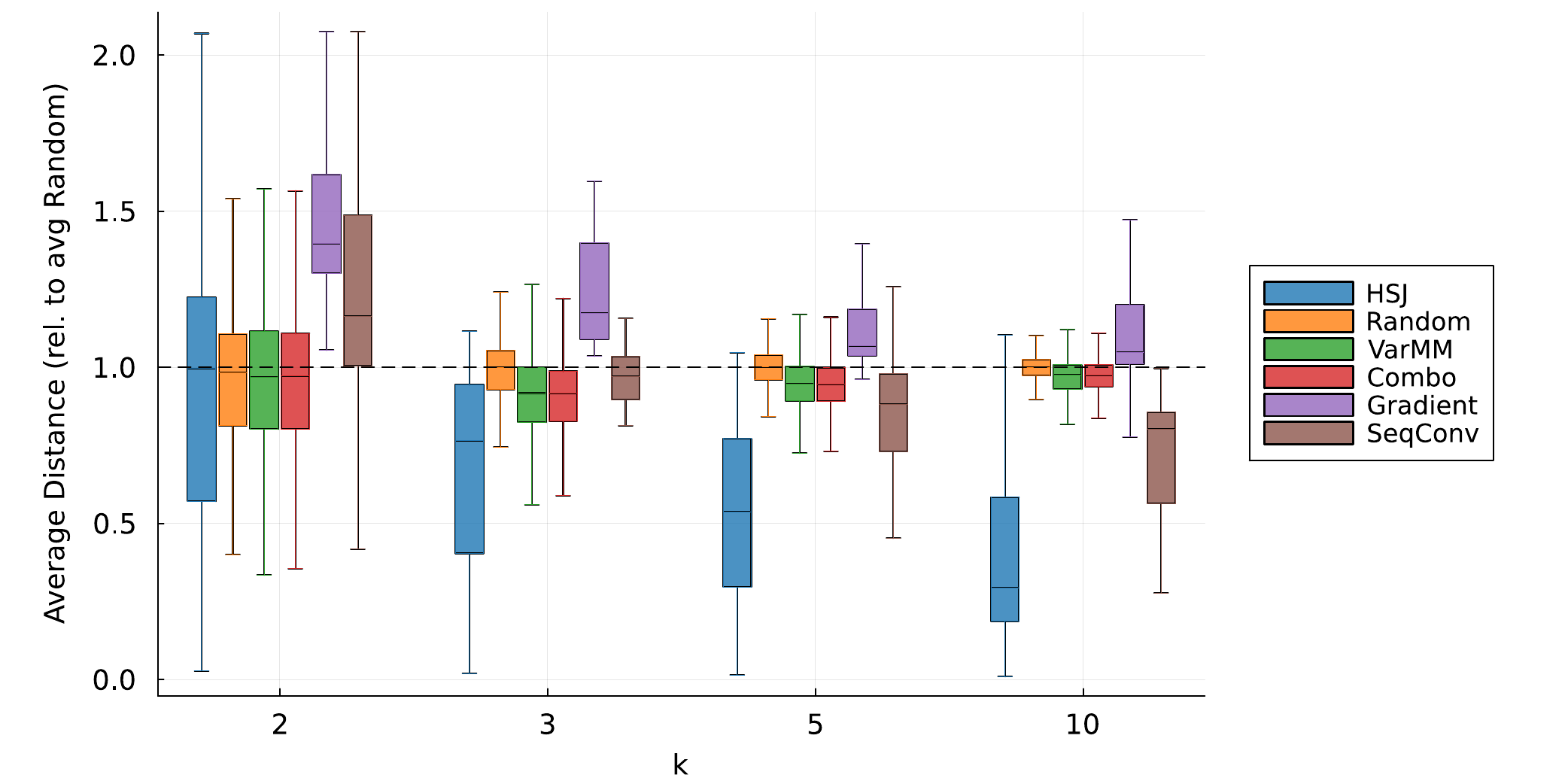}
  \caption{Average distance}
\end{subfigure}%
\hfill
\begin{subfigure}{.7\textwidth}
  \centering
  \includegraphics[width=\textwidth]{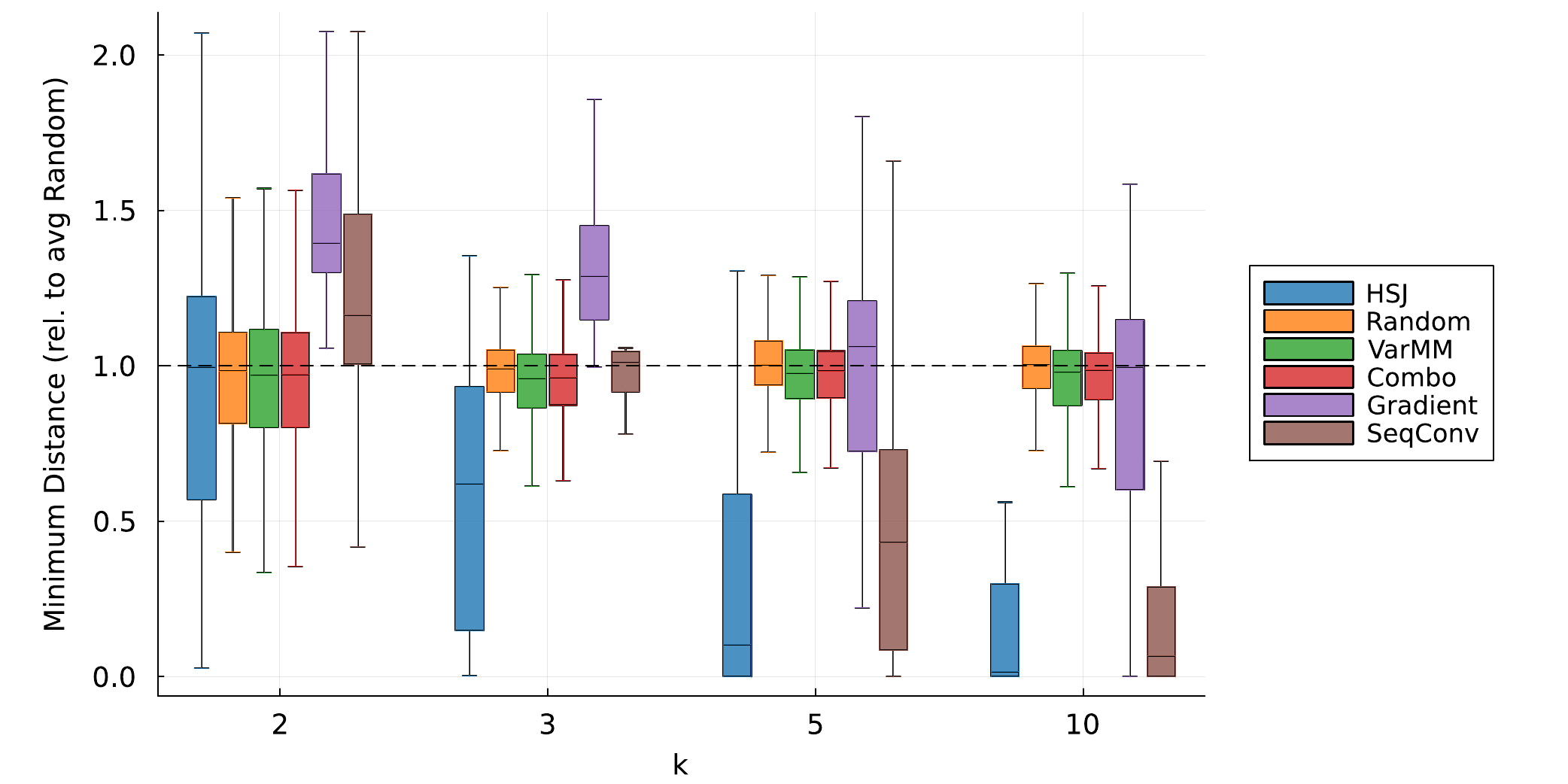}
  \caption{Minimum distance}
\end{subfigure}
\hfill
\begin{subfigure}{.7\textwidth}
  \centering
  \includegraphics[width=\textwidth]{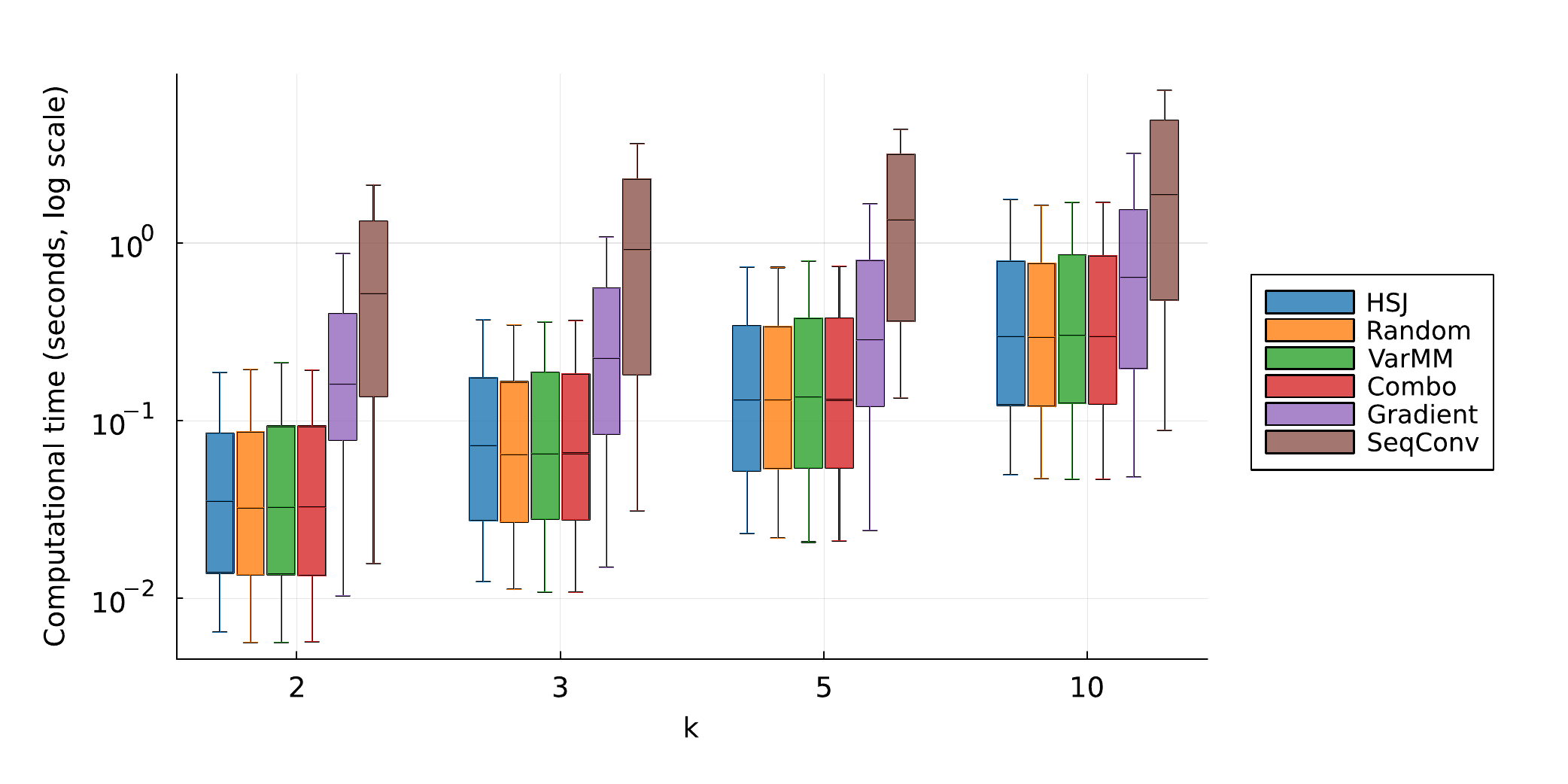}
  \caption{Computational time (in seconds, $\log_{10}$ scale)}
\end{subfigure}
    \caption{Comparative performance of several algorithms for generating diverse near-optimal solutions from $\mathcal{P}_\epsilon$ (with $\epsilon =0.1$), in terms of average distance ${D}_{\texttt{avg}}$, minimum distance ${D}_{\texttt{min}}$, and computational time. For ${D}_{\texttt{avg}}$ and ${D}_{\texttt{min}}$, values are normalized so that the average performance of Random is equal to 1.} \label{fig:all_methods_NETLIB}
\end{figure}

The results are reported in Figure~\ref{fig:all_methods_NETLIB}. 
First, we should comment on the very strong performance of Random, which generates solutions by sampling search directions at random. It significantly outperforms the HSJ approach of \citet{brill1982modeling}, in terms of both average and minimum distance, with comparable computation time (within 0.1 seconds in our experiments)---despite the fact that we did not leverage the opportunity to parallelize the computations in our implementation. Furthermore, changing the sampling distribution as done in the VarMM or Combo methods does not materially change performance. Hence, Random appears to be an effective, robust, and easy-to-implement approach for generating diverse near-optimal solutions. 

As observed in Figure~\ref{fig:all_methods_NETLIB}, there might be opportunities to further improve the generation of diverse solutions, especially for low values of $k$. 
Defining search directions $\bm{c}^{(i)}$ using first-order information of the diversity measure instead of sampling them at random, as implemented by Gradient, improves diversity (i.e., higher average and minimum pairwise distances) for small values of $k$, at a moderate computational cost, and hence appears to be a promising direction. 
Regarding the random-direction method, there are opportunities to further improve its scalability and performance, by leveraging parallelization or rejection sampling. Also, we focused our benchmarking on linear optimization instances. The random-direction method (and most MGA-like approaches) can be applied to conic and convex optimization problems, although its performance on these more generic problem classes ought to be confirmed.

\clearpage
\section{The Measure $D_{\texttt{min}}$ in High Dimensions} \label{sec:a.dmin}
In this section, we illustrate that, in high dimensions, {using } $D_{\texttt{min}}$ {as a diversity metric and explicitly optimizing for diversity} will yield points on the boundary even for large {values of} $k$. {Unlike the average pairwise distance metric $D_{\texttt{avg}}$, the minimum pairwise distance $D_{\texttt{min}}$ is not convex, so it is not obvious that maximizing $D_{\texttt{min}}$ incentivizes solutions on the boundary.}

Consider the following problem
\begin{align}
    \max_{\bm{x}_1,\dots,\bm{x}_k \in \mathcal{B}} \: D_{\min}(\bm{x}_1, \dots, \bm{x}_k), \label{eqn:max.diversity.ball}
\end{align}
where $\mathcal{B}$ is the $n$-dimensional unit ball, {$\mathcal{B} = \{ \bm{x} \in \mathbb{R}^n \: : \: \| \bm{x} \|_2 \leq 1 \}$}. This convex region has the highest volume/surface ratio, and therefore Problem \eqref{eqn:max.diversity.ball} has the lowest number of solutions on the boundary compared to other convex regions. For this problem, we are interested in finding a threshold value $K$ such that for all  $k \leq K$, optimal solutions $\bm{x}_1,\dots,\bm{x}_k$ to Problem \eqref{eqn:max.diversity.ball} lie on the boundary of $\mathcal{B}$ (i.e., on the unit sphere).

To get a lower bound on $K$, we analyze how large $k$ can be while all optimal points still lie on the boundary. {As soon as an optimal point can be in the interior of the ball, then, by symmetry, the center of the ball, $\bm{0}$, can be an optimal point.
In addition, for any $\bm{x}$ on the sphere, $\| \bm{x} - \bm{0}\|_2 = \| \bm{x} \|_2 = 1$ so}
the origin is not one of the optimal points {as long as we can find $k$ points on the sphere such that $D_{\min}(\bm{x}_1, \dots, \bm{x}_k) = \min_{i \neq j} \| \bm{x}_i - \bm{x}_j\|_2 > 1$.}

More precisely, we {restrict our attention to} all $2^n$ points on the ball {of the form} $(\pm 1,\pm 1, \cdots,\pm 1)/\sqrt{n}$. The question is now: what is the maximal number of these $2^n$ points for which we still have $D_{\texttt{min}}>1$? In coding theory notation, this maximal number is denoted $A_2(n,\lceil \sqrt{n}/2 \rceil)$, the maximum number of vectors in a binary code of word length $n$ and with minimum Hamming distance $\lceil \sqrt{n}/2 \rceil$.
For $n=10$, this number is 72; for $n=20$, it is 40,960; and for $n=25$, it is known to be at least $2^{20}$.\footnote{See  
\url{https://aeb.win.tue.nl/codes/binary-1.html}.}

\bibliographystyle{plainnat}
\bibliography{bibliography}

\end{document}